\documentclass[12pt,letterpaper]{article}

\usepackage[T1]{fontenc}
\usepackage[utf8]{inputenc}
\usepackage{lmodern}
\usepackage[english]{babel}
\usepackage[width=5.45in,height=8.05in]{geometry}
\usepackage{amsmath,amssymb,amsthm}
\usepackage{microtype}
\usepackage{enumitem}
\usepackage[hidelinks,bookmarksnumbered,pdfusetitle]{hyperref}
\hypersetup{pdfkeywords={Polynomial vector fields, Lie algebras of derivations,
  finite-dimensionality, Lie systems, symbolic computation}}

\title{An algorithmic criterion for finite-dimensionality\\
  of Lie algebras of planar polynomial vector fields}
\author{Dmitry Lyakhov}
\date{}

\allowdisplaybreaks[1]
\theoremstyle{plain}
\newtheorem{theorem}{Theorem}
\newtheorem{lemma}[theorem]{Lemma}
\newtheorem{proposition}[theorem]{Proposition}
\theoremstyle{definition}
\newtheorem{definition}[theorem]{Definition}
\newtheorem{example}[theorem]{Example}

\newcounter{algorithm}
\newcounter{code}
\newenvironment{procedure}[2]{%
  \par\addvspace{\bigskipamount}\noindent
  \begin{minipage}{\linewidth}
  \refstepcounter{algorithm}\setcounter{code}{0}%
  \setlength{\parindent}{0pt}%
  \hrule\smallskip
  \textbf{Algorithm \thealgorithm.}\enspace\textit{#1}\,#2.\par
  \smallskip\hrule\smallskip\footnotesize
}{\par\smallskip\hrule\end{minipage}\par\addvspace{\bigskipamount}}
\newcommand{\stepcode}[2][0]{%
  \par\stepcounter{code}\hangindent=\dimexpr 2.2em+#1em\relax
  \makebox[2.2em][r]{\arabic{code}.\enspace}\hspace*{#1em}#2\par}
\newcommand{\kw}[1]{\textbf{#1}}

\newcommand{\C}{\mathbb C}
\newcommand{\Q}{\mathbb Q}
\newcommand{\Z}{\mathbb Z}
\newcommand{\A}{\mathcal A}
\newcommand{\T}{\mathcal T}
\newcommand{\ord}{\operatorname{ord}}
\newcommand{\ad}{\operatorname{ad}}
\newcommand{\Span}{\operatorname{span}}

\begin{document}
\maketitle

\begin{abstract}
Given a finite set of polynomial vector fields with rational coefficients,
we consider the problem of determining whether the Lie algebra generated
by these fields is finite-dimensional. The usual procedure of adjoining
successive commutators terminates whenever the algebra is finite-dimensional.
In order to obtain a decision algorithm, we derive necessary and sufficient
conditions for infinite-dimensionality in one and two variables. In one
variable it suffices to compute the commutators of length at most three.
In two variables we distinguish four types of certificates of infinite
dimension, each of which can be verified by a finite calculation. For one of these certificates we prove that
restriction to a transverse line preserves all linear relations among
the iterated commutators. A degree estimate for the resulting univariate
polynomials then gives a finite test of their linear independence. On the basis of these results we construct a general
algorithm for the plane and a second algorithm for homogeneous
generators. In the finite-dimensional case both algorithms construct
a basis of the algebra. We illustrate the results by examples arising
in kinetic theory, population dynamics and the control of systems of
ordinary differential equations.
\end{abstract}

\section{Introduction}\label{sec:statement}

The computation of the Lie algebra generated by a given set of vector
fields is one of the basic steps in the symbolic analysis of systems
of ordinary differential equations. For instance, in order to apply
the Lie--Scheffers theorem to a system with time-dependent coefficients,
one has to determine whether the family of vector fields obtained by
fixing the time variable is contained in a finite-dimensional Lie
algebra. In this case the general solution can be expressed locally
in terms of a finite number of particular solutions and arbitrary
constants. We refer to Cari\~nena and de~Lucas~\cite{LieSystems} for an account of Lie
systems and to Campoamor-Stursberg et~al.~\cite{Mixed2026} for the related problem of mixed
superposition rules.

For polynomial vector fields the construction of the algebra is quite
straightforward as long as its dimension is finite. Starting with the
given fields, one computes their commutators and adjoins those which
are linearly independent of the fields already obtained. At each step,
linear independence can be checked by comparing the coefficients of
monomials. The difficulty is to decide whether this process will terminate.
Even for two quadratic vector fields on the plane the dimension of the
resulting algebra, when finite, may be arbitrarily large. Consequently,
the degrees and the number of the generators alone do not determine
how far the computation has to be carried.

The problem also occurs in the construction of exact reductions of
dynamical systems. In kinetic theory, a finite-dimensional space of
observables closed under the Poisson bracket leads to closed equations
for the corresponding moments when the Hamiltonian depends only on
these moments~\cite{GBT,CP}. In the case of a population undergoing
birth, death and immigration, the relation between the birth and
immigration rates affects the Lie algebra of the operators in the
equation for the probability generating function~\cite{Ohkubo,GN}.

A further application concerns systems of differential equations
subject to a common input. As shown by Cestnik and Martens~\cite{CM}, the evolution of
an ensemble of complex Riccati equations can be described by a single
M\"obius transformation, irrespective of the number of equations.
This reduction also imposes restrictions on the configurations which
can be reached by varying the input. The latter question arises in
the study of exact interpolation by controlled ordinary differential
equations~\cite{CLT,GV}. We shall use the orbit theorem of
Sussmann~\cite{Sussmann} to examine the effect of a polynomial perturbation
of the Riccati equation on this interpolation problem.

Several approaches to the finite-dimensionality problem make use of
the monomials occurring in the generators. For derivations homogeneous
with respect to the fine multigrading of the polynomial ring,
Arzhantsev et~al.~\cite{AGL} give, in particular, a criterion for the case in which
none of the given derivations is locally nilpotent. In connection
with the verification of nonlinear superposition, Treumova et~al.~\cite{TLM} consider
the vertices of the Newton polytopes of two vector fields.
In Sect.~\ref{sec:worked} we give an example in which the Lie algebra
is infinite-dimensional although no pair of its elements satisfies
the vertex conditions of Treumova et~al.~\cite[Theorem~5.2]{TLM}.

In this paper we present a decision algorithm for arbitrary polynomial
vector fields in one or two variables with rational coefficients.
Our approach is based on two observations. First, let two
fields vanish together with their first derivatives at a rational
point. If their lowest homogeneous terms do not commute, we can
either construct commutators of increasing order or compute a bound
on the orders of all nonzero fields in the algebra at this point. Secondly, if the
terms of order at least two commute at a generic point, an
infinite-dimensional algebra of rank two admits a common invariant
direction. We use this direction to reduce the remaining computations
to questions concerning vector fields in one variable and the iterates
of a first-order differential operator. For homogeneous generators
we obtain a second algorithm which computes the algebra degree by degree.

The paper is organized as follows. In Sect.~\ref{sec:problem} we
formulate the problem, solve it in one variable and state the criterion
for the plane. Sections~\ref{sec:structural} and~\ref{app:tangent}
are devoted to the local analysis of commutators and to the study
of invariant directions, respectively. In Sect.~\ref{sec:procedure}
we complete the proof of the criterion and present the two algorithms.
Section~\ref{sec:worked} contains examples illustrating their application
and the role of the hypotheses. In Sect.~\ref{sec:conclusion} we
summarize the results and discuss the limitations of the method.

\section{The closure problem}\label{sec:problem}

\subsection{Formulation of the problem}

Let $X_1,\ldots,X_r$ be polynomial vector fields in $n$ variables,
\begin{equation}\label{eq:input}
 X_i=\sum_{j=1}^{n} f_{ij}(x)\partial_j,\qquad
 f_{ij}\in\Q[x_1,\ldots,x_n],\qquad \partial_j=\frac{\partial}{\partial x_j}.
\end{equation}
We denote by $\A$ the Lie algebra generated by these fields over $\Q$
and use the convention $[X,Y]=XY-YX$ and $\ad_X Y=[X,Y]$.
Unless otherwise specified, linear combinations and dimensions are
taken over $\Q$. Our aim is to decide whether $\dim\A<\infty$ and,
if so, to construct a basis of $\A$.

To this end we consider the ascending sequence of vector spaces
\begin{equation}\label{eq:closure}
 L_0=0,\qquad L_1=\Span\{X_1,\ldots,X_r\},\qquad
 L_{k+1}=L_k+\sum_{i=1}^r[X_i,L_k]\quad(k\ge1).
\end{equation}
By the Jacobi identity, any Lie word is a linear combination of
right-nested commutators of the same length. Hence $L_k$ is the span
of all words of length at most $k$ and $\A=\bigcup_{k\ge1}L_k$.
If $L_{k+1}=L_k$, then $L_k=\A$. Conversely, if $\A$ is
finite-dimensional, this equality is attained after finitely many steps.

We call a finite collection of data a \emph{certificate of infinite
dimension} if the data can be checked by a finite calculation and a
successful check implies that all inclusions in~\eqref{eq:closure}
are strict. The principal result of this paper is the following theorem.

\begin{theorem}\label{thm:main}
For $n=1,2$ there exists an algorithm which, for any finite set
of vector fields~\eqref{eq:input}, terminates and returns either a
basis of $\A$ or a certificate of infinite dimension. The result
remains valid for the complex Lie algebra generated by the same
fields, with the same basis in the finite-dimensional case.
\end{theorem}

The assertion concerning the ground field follows from the fact that
the coefficient matrix of any finite family of Lie words has rational
entries. Its rank is the same over $\Q$, $\mathbb R$ and $\C$.
Thus it suffices to carry out the computations over $\Q$. We first
settle the one-dimensional case. The proof for the plane will be
completed in Sect.~\ref{sec:procedure}.

\subsection{Vector fields in one variable}\label{app:line-symbols}
We first establish a dimension bound for Lie algebras of vector fields in
one variable. We formulate the result for formal power series, since we
shall also apply it to fields obtained by Taylor expansion.

\begin{lemma}\label{lem:line-local}
Let $k$ be a field of characteristic zero. Every finite-dimensional Lie
subalgebra of $k[[t]]\partial_t$ has dimension at most three.
\end{lemma}
\begin{proof}
Denote by $\mathcal O$ the set of orders of the nonzero elements of the
subalgebra. Since vector fields of distinct orders are linearly independent,
$\mathcal O$ is finite. Moreover, a field is uniquely determined by its
coefficients of orders in $\mathcal O$. Indeed, the first nonzero
coefficient of the difference of two distinct fields must have an order
belonging to $\mathcal O$.

Consider two fields of orders $a<b$. Their bracket has order $a+b-1$,
as its leading coefficient is the product of their leading coefficients
multiplied by $b-a$. If $a\ge2$, successive bracketing with the field
of order $a$ yields all orders $b+j(a-1)$, $j\ge0$, contrary to the
finiteness of $\mathcal O$. Consequently, $\mathcal O$ contains at most
one integer greater than one, and the dimension is at most three.
\end{proof}

It follows that the first three spaces in~\eqref{eq:closure} suffice
for the decision in~one~variable.
\begin{theorem}\label{thm:line}
For $n=1$ the Lie algebra $\A$ is finite-dimensional if and only if
$\dim L_3\le3$. The index cannot be decreased. For the fields
$\partial_x,x^3\partial_x$ we have $\dim L_1=2$, $\dim L_2=3$
and $\dim L_3=5$.
\end{theorem}
\begin{proof}
Embedding the polynomial vector fields into $\Q[[x]]\partial_x$ and
applying Lemma~\ref{lem:line-local}, we obtain the necessity of the
condition $\dim L_3\le3$. To prove sufficiency, observe that $L_1=\A$
whenever $\dim L_1\le1$. If $\dim L_1\ge2$ and $\dim L_3\le3$, at least
one of the inclusions $L_1\subseteq L_2\subseteq L_3$ is an equality.
Hence $L_3=\A$ by~\eqref{eq:closure}.

For the generators $\partial_x$ and $x^3\partial_x$, the only additional
basis element of $L_2$ is $x^2\partial_x$. Bracketing this field with
the two generators yields nonzero multiples of $x\partial_x$ and
$x^4\partial_x$, respectively. Thus the dimensions of the first three
spaces are $2,3,5$, which proves the sharpness of the criterion.
\end{proof}

\subsection{Initial homogeneous components}\label{sec:criterion}

For a nonzero polynomial vector field $X$ in two variables and a
point $p\in\Q^2$, let $X^{(p)}$ denote the first nonzero homogeneous
component of its Taylor expansion at $p$. We call its degree the
order of $X$ at $p$ and denote it by $\ord_p X$. If the initial
components of $X$ and $Y$ have a nonzero bracket, this bracket is
the initial component of $[X,Y]$. We shall need a condition which
ensures that this property persists under repeated commutation.

Let $g$ be a homogeneous vector field of degree $d\ge2$ and put
$\mu_g=d-1$. Given a line $\tau$ through the origin, choose linear
coordinates $(z,y)$ over $\overline{\Q}$ such that $\tau$ is
defined by $y=0$. Assign the weights $a-1$ and $a$ to the monomial
fields $y^az^b\partial_y$ and $y^az^b\partial_z$, respectively.
Let $w_g$ be the least weight occurring in $g$. We shall call
the sum of the terms of this weight the \emph{symbol} of $g$
along $\tau$ and write it in the form
\begin{equation}\label{eq:symbol}
 M(u_g,U_g)=y^{w_g}z^{\mu_g-w_g}
 (U_{g,y}y\partial_y+U_{g,z}z\partial_z),\qquad
 u_g=(w_g,\mu_g-w_g).
\end{equation}
Here and below the coordinates of $u_g$ and $U_g$ are listed in the
order $(y,z)$. If an exponent in the prefactor is negative, the
corresponding coordinate in parentheses cancels it. For two fields
$g,h$ we introduce the notation
\begin{equation}\label{eq:bracket-vector}
\begin{aligned}
 \kappa(g,h)&=U_g\cdot u_h,\qquad \lambda(g)=U_g\cdot u_g,\\
 \mathbf b(g,h)&=\kappa(g,h)U_h-\kappa(h,g)U_g .
\end{aligned}
\end{equation}

\begin{definition}\label{def:witness}
An ordered pair $(g,h)$ is called a \emph{witness} along $\tau$ if
\begin{equation}\label{eq:witness}
 \mathbf b(g,h)\ne0,\qquad
 \kappa(g,h)+j\lambda(g)\ne0\quad(j=0,1,\ldots).
\end{equation}
\end{definition}
The first condition in~\eqref{eq:witness} excludes cancellation in
the first commutator. The second condition excludes cancellation in
the subsequent commutators. In Sect.~\ref{app:symbols} we prove
these assertions and show that both conditions are independent of
the choice of coordinates adapted to $\tau$.

\subsection{A criterion for vector fields in two variables}

To formulate the criterion for the plane, we shall also need
to compare the directions of polynomial vector fields. Put $R=\Q[x_1,x_2]$ and $F=\Q(x_1,x_2)$. A nonzero
field $V$ is called \emph{primitive} if its components are relatively
prime. For such a field we use the notation
\[
 K=\ker(V:F\to F),\qquad \T_V=RV,\qquad I=\A\cap\T_V .
\]
By primitivity, $\T_V$ consists of all polynomial fields parallel
to $V$. We say that the generators normalize the direction of $V$ if
\begin{equation}\label{eq:normalizer}
 \det(V,[X_i,V])=0,\qquad i=1,\ldots,r.
\end{equation}
In this case $I$ is an ideal of $\A$ by the Jacobi identity and the
Leibniz rule.

Consider the following four conditions. In each of them an element
of $\A$ is specified by a finite rational linear combination of Lie
words in the given generators.
\begin{enumerate}[label=\textup{(C\arabic*)},leftmargin=*]
\item\label{cert:local}\emph{Local growth.} There exist $p\in\Q^2$
and $X,Y\in\A$ of orders at least two at $p$ such that
$(X^{(p)},Y^{(p)})$ is a witness along a line $\tau$ defined over
$\overline{\Q}$.
\item\label{cert:tangent}\emph{Rank in a given direction.}
For a primitive $V$ there exist four fields $f_iV\in\A$ which are
linearly independent over $\Q$ and whose span over $K$ has dimension
at least three. Condition~\eqref{eq:normalizer} is not required.
\item\label{cert:orbit}\emph{Adjoint orbit.} There exist $X,Z\in\A$,
$Z\ne0$, such that
\begin{equation}\label{eq:orbit-certificate}
 \det(Z,[X,Z])=0,\qquad [Z,[X,Z]]=0
\end{equation}
and the fields $\ad_X^j Z$, $j\ge0$, are linearly independent.
For the verification of this condition one specifies a coordinate
line transverse to $Z$ at a generic point of the line.
\item\label{cert:quotient}\emph{Transverse rank.} There exists a
primitive $V$ satisfying~\eqref{eq:normalizer} such that four elements
of $\A$ are linearly independent modulo $\T_V$.
\end{enumerate}

\begin{theorem}\label{thm:criterion}
The Lie algebra $\A$ is infinite-dimensional if and only if at least
one of the conditions \textup{(C1)--(C4)} is satisfied. Each condition
admits a finite verification for the specified data. The existence of
a certificate of any given type is invariant under polynomial
automorphisms of the plane over $\Q$.
\end{theorem}

The distinction between finding a certificate and verifying it is
essential here. For example, take $X=xy\partial_x+\partial_y$ and
$Z=\partial_x$. We have $[X,f(y)Z]=(f'-yf)Z$. Starting with $f=1$,
the degree increases by one at each step. This proves \textup{(C3)}
with the transverse line $x=0$, even if arbitrary generators are
adjoined to $X,Z$. In general, the two identities~\eqref{eq:orbit-certificate}
will enable us to reduce the verification of \textup{(C3)} to a
univariate calculation of this kind. For the converse implication
we first investigate the circumstances under which \textup{(C1)}
can fail.

\section{Local analysis of the commutators}\label{sec:structural}

\subsection{Invariant lines of homogeneous vector fields}

Let $g$ and $g'$ be two homogeneous vector fields of degrees at least
two such that $[g,g']\ne0$. We shall show that the examination
of a finite set of lines suffices either to find a witness among
$g,g'$ and $[g,g']$ or to obtain a bound on the degrees. Unless
one of these three fields is purely radial, the lines to be examined
are the invariant lines of $g$ and $g'$ through the origin.

Denote the Euler vector field by $E=x_1\partial_1+x_2\partial_2$
and put $h_g=\det(E,g)$. We call $g$ \emph{purely radial} if $h_g$
vanishes identically. Otherwise $h_g$ is a binary form of degree
$\mu_g+2$. The linear factors of $h_g$ over $\overline{\Q}$ define
the set $T_g$ of invariant lines of $g$ through the origin.

For a fixed line $\tau$ the symbol~\eqref{eq:symbol} is called
\emph{radial} if $U_{g,y}=U_{g,z}$. For a nonradial symbol we introduce
the two quantities
\begin{equation}\label{eq:rho-charge}
 \rho_g=\frac{U_{g,z}}{U_{g,z}-U_{g,y}},\qquad
 c_g=\mu_g\rho_g-w_g.
\end{equation}
We shall refer to $\rho_g$ and $c_g$ as the ratio and the charge
of the symbol, respectively. The following definition singles out
the case in which a bound on the degree can be computed.

\begin{definition}
Two fields $g_+,g_-$ form a \emph{bounded pair} along $\tau$ if their
symbols are nonradial, their ratios are rational, $\rho_+<\rho_-$,
$c_+<0<c_-$, and neither ordering of the fields is a witness along
$\tau$. The bound associated with the~pair~is
\begin{equation}\label{eq:bound}
 B=\frac{\max(c_-,-c_+)}{\rho_--\rho_+}.
\end{equation}
\end{definition}

\begin{theorem}\label{thm:dichotomy}
Let $g,g'$ be homogeneous vector fields of degrees at least two
and let $Z=[g,g']\ne0$. If one of $g,g',Z$ is purely radial, then
along any line through the origin some ordered pair of these three
fields is a witness. Otherwise there exists a line in $T_g\cup T_{g'}$
along which either two of the three fields form a witness or $g,g'$
form a bounded pair.

For a bounded pair we have $\mu_\pm\le B$. If $H$ is a nonzero
homogeneous field with $\mu_H>B$, then at least one of the pairs
$(g_+,H)$ and $(g_-,H)$ is a witness along the same line.
\end{theorem}

\subsection{Weights and multiplicities}\label{app:symbols}

We now consider nonzero homogeneous vector fields on the plane of degree
at least two and allow coefficients in $\overline{\Q}$. The proof of
Theorem~\ref{thm:dichotomy} relies on the relation between the least
weight of a field along a line $\tau$ and the multiplicity of the
corresponding linear factor of $h_g$.

In coordinates adapted to $\tau$, write the components of a homogeneous
field $g$ of degree $d$ in the form
\[
 g^y=\sum_{a=0}^d p_a y^az^{d-a},\qquad
 g^z=\sum_{a=0}^d q_a y^az^{d-a},\qquad p_{d+1}=q_{-1}=0.
\]
For $-1\le w\le d$, the coefficient vector of the part of weight $w$
in~\eqref{eq:symbol} is $(p_{w+1},q_w)$. Under a change of adapted
coordinates $y'=\alpha y$, $z'=\beta z+\gamma y$, $\alpha\beta\ne0$,
the least weight remains unchanged and the coefficient vector transforms
according to
\[
 U'_g=\alpha^{-w_g}\beta^{w_g-\mu_g}U_g .
\]
Indeed, each occurrence of the shear term in the expansion of a power
of $z$ increases the weight. The same holds for the term
$\gamma\partial_{z'}$ in $\partial_y$. Thus only the diagonal part of
the substitution contributes to the least weight, giving the factor
displayed above. It follows that the ratio, the charge and the conditions
in~\eqref{eq:witness} are independent of the choice of adapted coordinates.

Let $k_\tau(g)$ denote the multiplicity of the linear factor defining
$\tau$ in $h_g$, with $k_\tau(g)=\infty$ if $h_g=0$. Up to a nonzero
constant factor we have
\[
 h_g=z g^y-y g^z=\sum_{a=0}^{d+1}(p_a-q_{a-1})y^a z^{d+1-a}.
\]
The first possibly nonzero coefficient occurs at $a=w_g+1$ and is
equal to $U_{g,y}-U_{g,z}$. Consequently, $w_g\le k_\tau(g)-1$, with
equality precisely when the symbol is nonradial. In particular, a purely
radial field has a radial symbol along every line.

To determine the least weight of a bracket, we first compute the
bracket of two monomials. Direct differentiation gives
\begin{equation}\label{eq:monomial}
 [M(u,U),M(v,W)]=M(u+v,(U\cdot v)W-(W\cdot u)U).
\end{equation}
Since the weights add, only the bracket of the two symbols can
contribute to the term of weight $w_g+w_h$. Hence, for $Z=[g,h]\ne0$
we have $\mu_Z=\mu_g+\mu_h$ and
\begin{equation}\label{eq:weight-addition}
 \begin{cases}
 w_Z=w_g+w_h,\quad U_Z=\mathbf b(g,h), &\mathbf b(g,h)\ne0,\\
 w_Z\ge w_g+w_h+1, &\mathbf b(g,h)=0.
 \end{cases}
\end{equation}

\begin{lemma}\label{lem:chain}
If $(g,h)$ is a witness along $\tau$, then $\ad_g^jh$ is nonzero and
homogeneous of degree $\deg h+j\mu_g$ for every $j\ge0$.
\end{lemma}
\begin{proof}
Put $\kappa=\kappa(g,h)$ and $\lambda=\lambda(g)$. By~\eqref{eq:monomial},
the coefficient vectors of the terms of weight $w_h+jw_g$ in the
successive brackets satisfy
\[
 D_0=U_h,\qquad
 D_{j+1}=(\kappa+j\lambda)D_j-(D_j\cdot u_g)U_g .
\]
By hypothesis, $D_1=\mathbf b(g,h)\ne0$. Suppose $D_j\ne0$ for some
$j\ge1$. If $D_j$ and $U_g$ are linearly independent, then
$\kappa+j\lambda\ne0$ implies $D_{j+1}\ne0$. Otherwise $D_j=aU_g$
for some $a\ne0$, and substitution yields
$D_{j+1}=a(\kappa+(j-1)\lambda)U_g\ne0$ by~\eqref{eq:witness}.
Induction now gives the assertion.
\end{proof}

For instance, consider $g=z^2\partial_z$ and $h=z^2\partial_y$ along
$y=0$. In this case $u_g=(0,1)$, $u_h=(-1,2)$ and
$\kappa+j\lambda=2+j$. Direct computation yields
$\ad_g^j h=(j+1)!\,z^{j+2}\partial_y$.

\subsection[Bounds on the degrees of the homogeneous components]{Bounds on the degrees of the\\homogeneous components}
Fix a line $\tau$. If $U_g=a(1,1)$ is radial, then
$\kappa(g,h)+j\lambda(g)=a(\mu_h+j\mu_g)\ne0$ for all $j\ge0$.
In this case $\mathbf b(g,h)$ can vanish only if $U_h$ is also radial
and $\mu_h=\mu_g$. For a nonradial symbol we write
$U_g=t_g(\rho_g-1,\rho_g)$, where $t_g\ne0$. It follows that
\[
 \lambda(g)=t_g c_g,\qquad
 \kappa(g,h)=t_g(\mu_h\rho_g-w_h).
\]
If $U_h$ is nonradial as well, the last expression in parentheses can be
written as $c_h+\mu_h(\rho_g-\rho_h)$.

\begin{lemma}\label{lem:failure}
Suppose that $U_g$ is nonradial and $(g,h)$ fails to satisfy
\eqref{eq:witness}. If $c_g=0$, then $\mu_h\rho_g=w_h$. Otherwise
\[
 q(g,h)=\frac{\mu_h\rho_g-w_h}{c_g}\in\Z_{\le0}\cup\{1\}.
\]
If $q(g,h)=1$, then $U_h$ is nonradial,
$(\rho_h,c_h)=(\rho_g,c_g)$ and $\mathbf b(g,h)=0$.
For $\mu_g\ne\mu_h$, both $\rho_g$ and $c_g$ are rational.
\end{lemma}
\begin{proof}
If $\kappa(g,h)+j\lambda(g)=0$ for some $j\ge0$, then
$\mu_h\rho_g-w_h=-jc_g$. It remains to consider the case
$\mathbf b(g,h)=0$. For linearly independent directions this equality
implies $\kappa(g,h)=\kappa(h,g)=0$. For $U_h=aU_g$ the bracket
vector reduces to $a(\kappa(g,h)-\lambda(g))U_g$. Its vanishing
therefore implies $\rho_h=\rho_g$ and $c_h=c_g$. These alternatives
give all the stated restrictions on $q(g,h)$, including the exceptional
value $1$, and imply $\mu_h\rho_g=w_h$ when $c_g=0$.

In the latter case $\rho_g=w_g/\mu_g$ is rational. For $c_g\ne0$,
putting $q=q(g,h)$ gives
$(\mu_h-q\mu_g)\rho_g=w_h-qw_g$. Since $q\le0$ or $q=1$, the
coefficient of $\rho_g$ is nonzero whenever $\mu_g\ne\mu_h$.
The rationality of $c_g$ follows from~\eqref{eq:rho-charge}.
\end{proof}

\paragraph{Charges of the same sign.}
Suppose that both symbols are nonradial, their ratios are rational and
$c_gc_h>0$. If neither ordering satisfies~\eqref{eq:witness}, the two
ratios and the two charges coincide, and $\mathbf b(g,h)=0$. Indeed,
Lemma~\ref{lem:failure} gives this conclusion if one of the two values
of $q$ is $1$. Otherwise we would have
\[
 \frac{c_h+\mu_h(\rho_g-\rho_h)}{c_g}\le0,\qquad
 \frac{c_g+\mu_g(\rho_h-\rho_g)}{c_h}\le0.
\]
Since the charges have the same sign, these inequalities imply
opposite strict inequalities between $\rho_g$ and $\rho_h$.

\paragraph{The degree bound for a bounded pair.}
Let $\Delta=\rho_--\rho_+>0$ and suppose that neither $(g_+,H)$ nor
$(g_-,H)$ satisfies~\eqref{eq:witness}. If both values of $q$ were
nonpositive, the inequalities $c_+<0<c_-$ would imply
\[
 \mu_H\rho_+-w_H\ge0\ge\mu_H\rho_--w_H,
\]
contrary to $\Delta>0$. Hence one value of $q$ is $1$. The two values
cannot both be $1$, since $\rho_+\ne\rho_-$.
If $q(g_+,H)=1$, then $H$ has the same ratio and charge as $g_+$.
The inequality $q(g_-,H)\le0$ now gives $c_++\mu_H\Delta\le0$.
Similarly, $q(g_-,H)=1$ implies $c_--\mu_H\Delta\ge0$.
In either case $\mu_H\le B$ by~\eqref{eq:bound}. Taking $H=g_+$
and $H=g_-$ in turn yields $\mu_\pm\le B$, since $\mathbf b(g_\pm,g_\pm)=0$.

We are now in a position to prove the first assertion of Theorem~\ref{thm:dichotomy} by counting the linear factors of the forms $h_g,h_{g'}$ and $h_Z$.

\begin{proof}[Proof of Theorem~\ref{thm:dichotomy}]
Let $Z=[g,g']\ne0$. Since $\mu_Z=\mu_g+\mu_{g'}$, each of the three
fields has a partner of different degree. A field with a radial symbol
forms a witness with any such partner. This proves the assertion when
one of the fields is purely radial.

Suppose now that none of the three fields is purely radial. Fix a line
along which all six ordered pairs fail to satisfy~\eqref{eq:witness}.
All three symbols are then nonradial, and Lemma~\ref{lem:failure}
applied to pairs of distinct degrees shows that all ratios are rational.

We first show that none of the charges vanishes. A field of zero charge
and ratio $\theta$ would imply $w_Y=\theta\mu_Y$ for every member $Y$
of the triple, by Lemma~\ref{lem:failure}. If some $Y$ had nonzero
charge, choosing $Y'$ of different degree would give
$q(Y,Y')=\mu_{Y'}/\mu_Y>0$ with $q(Y,Y')\ne1$, which is impossible.
Thus all charges would vanish and all ratios would equal $\theta$.
In particular, $\mathbf b(g,g')=0$, whereas
$w_Z=\theta\mu_Z=w_g+w_{g'}$, contradicting~\eqref{eq:weight-addition}.

If $c_g$ and $c_{g'}$ have the same sign, the preceding argument for
equal signs gives $\mathbf b(g,g')=0$. Since $k_\tau(Y)=w_Y+1$ for
all three fields, it follows from~\eqref{eq:weight-addition} that
\begin{equation}\label{eq:mult}
 k_\tau(Z)\ge k_\tau(g)+k_\tau(g').
\end{equation}
For opposite signs, denote the fields by $g_+,g_-$ so that
$c_+<0<c_-$. If $\mathbf b(g_+,g_-)=0$, the directions must be
linearly independent, since proportional directions with zero bracket
vector have equal charges. Hence $\mu_-\rho_+=w_-$, and consequently
$\mu_-(\rho_--\rho_+)=c_->0$.

If $\mathbf b(g_+,g_-)\ne0$, we have $w_Z=w_++w_-$. The charge of
$Z$ has the same sign as that of one of $g_+,g_-$. Applying the
equal-sign argument to this pair gives equality of their ratios and
charges. Substituting these equalities into
$c_Z=(\mu_++\mu_-)\rho_Z-w_+-w_-$ yields
\[
 \mu_-(\rho_--\rho_+)=c_- \quad(c_Z<0),\qquad
 \mu_+(\rho_--\rho_+)=-c_+ \quad(c_Z>0).
\]
In both cases $\rho_+<\rho_-$, so the two fields form a bounded pair.

Finally, suppose that no line in $T_g\cup T_{g'}$ yields a witness or
a bounded pair. Then~\eqref{eq:mult} holds on this union. It also holds
on every other line, since there the right-hand side vanishes. Summing
the multiplicities of the linear factors over $\overline{\Q}$ gives
\[
 \mu_g+\mu_{g'}+2=\deg h_Z
 \ge\deg h_g+\deg h_{g'}=\mu_g+\mu_{g'}+4.
\]
This contradiction proves the theorem.
\end{proof}

\subsection{Taylor expansion at a generic point}\label{app:generic}

We next apply Theorem~\ref{thm:dichotomy} to the initial components
of elements of $\A$. In order to treat all expansion points
simultaneously, let $p_1,p_2$ be independent indeterminates and put
$p=(p_1,p_2)$, $F_p=\Q(p_1,p_2)$ and $v=x-p$. In the Lie algebra
$F_p\A$ the derivations act on the variables $x$ only. Let $H_d$ be
the space of homogeneous Taylor components of degree $d$ at $p$ of
the elements of $F_p\A$ whose components of lower degree vanish.
Write $H=\bigoplus_{d\ge0} H_d$ and $H_{\ge2}=\bigoplus_{d\ge2} H_d$.
By the rank of $\A$ we mean the dimension of its span over $F$.

At a rational point, the homogeneous terms of degree $d$ of planar
vector fields belong to a space of dimension $2(d+1)$. The filtration by
order is separated, since a polynomial whose Taylor coefficients all
vanish is identically zero. If $\A$ is infinite-dimensional, the kernel
of each finite jet map is nontrivial. Hence $\A$ contains fields of
arbitrarily high order. The same reasoning applies to $F_p\A$ at the
generic point, since extension of scalars preserves linear independence
of every finite set of fields.

Let $g,h$ be the initial terms of two fields of orders $d,e$,
respectively, with $d+e\ge1$. Differentiating their Taylor expansions
shows that their bracket has no term of degree less than $d+e-1$ and
that its term of degree $d+e-1$ is $[g,h]$. Thus the bracket on $H$
lowers total degree by one. Whenever $[g,h]\ne0$, it is the initial
term of the bracket of the original fields. Applying this observation
successively to Lemma~\ref{lem:chain} gives polynomial fields of strictly
increasing orders, which are therefore linearly independent.

In the bounded case of Theorem~\ref{thm:dichotomy}, the initial term
of any field of order greater than $B+1$ forms a witness with one of
$g_+,g_-$ as the first member of the pair. The corresponding iterated
brackets of the original fields again have strictly increasing orders.
If no such field exists, the jet map through degree $N=\lfloor B\rfloor+1$
is injective and its target has dimension
$\sum_{d=0}^N 2(d+1)=(N+1)(N+2)$.

We can now distinguish two cases according to whether $H_{\ge2}$
is abelian.
\begin{theorem}\label{prop:generic}
Suppose that $\A$ is infinite-dimensional and has rank two.
\begin{enumerate}[label=\textup{(\roman*)}]
\item If $H_{\ge2}$ is nonabelian, condition \textup{(C1)} holds
at every rational point in a nonempty Zariski open set.
\item If $H_{\ge2}$ is abelian, its elements are polynomial multiples
of a single vector $T(p)\in F_p^2\setminus\{0\}$ independent of $v$.
The corresponding rational direction has a primitive representative
normalized by $\A$. This direction can be determined from any seven
linearly independent elements of $\A$.
\end{enumerate}
\end{theorem}
\begin{proof}
In case~(i), choose two noncommuting homogeneous elements of $H_{\ge2}$.
Their representatives in $F_p\A$ are finite $F_p$-linear combinations
of Lie words with rational coefficients. Exclude the zeros of the
denominators of these combinations and of the numerator of one nonzero
coefficient of the bracket of their initial terms. At every remaining
rational point, the specialized fields belong to $\A$, retain their
orders and have noncommuting initial terms. Such points exist since
$\Q$ is infinite. Theorem~\ref{thm:dichotomy} and the preceding argument
now give \textup{(C1)} at each of these points. All the required lines
can be chosen over $\overline{\Q}$.

In case~(ii), the existence of fields of arbitrarily high order implies
that $H_{\ge2}$ is infinite-dimensional. We claim that its elements are
parallel over $F_p(v)$. Indeed, suppose that an abelian family contains
two fields $U,W$ linearly independent over $F_p(v)$. Any other member
has the form $aU+bW$. Commutation with $U$ and $W$ implies that both
fields annihilate $a$ and $b$. Since the two fields are independent,
both partial derivatives of each coefficient vanish. Thus $a,b\in F_p$
and the family spans a space of dimension at most two over $F_p$.
This contradicts the infinite dimension of $H_{\ge2}$.

The rank assumption gives $H_0=F_p^2$, since a nonzero determinant
of the components of two fields remains nonzero at the generic point.
Choose $0\ne G\in H_d$ with $d\ge3$. Bracketing with the two constant
coordinate fields shows that $\partial_{v_i}G\in H_{d-1}$ for $i=1,2$.
Both derivatives are therefore parallel to $G$. Taking a nonzero
component of $G$ as denominator, we see that the ratio of the two
components has both partial derivatives equal to zero. It follows that
the common direction is represented by a vector
$T(p)\in F_p^2\setminus\{0\}$ independent of $v$.

It remains to prove that $\A$ normalizes this direction. Let
$Y(p,x)\in F_p\A$ have initial term $q(p,v)T(p)\ne0$ of degree $d\ge2$.
For $X\in\A$ the field
\[
 \nabla_XY=[X(x),Y(p,x)]+\sum_i X^i(p)\partial_{p_i}Y(p,x)
\]
belongs to $F_p\A$, since differentiation with respect to $p_i$ keeps
$x$ fixed and acts only on the coefficients of a linear combination
of fields in $\A$. Substituting $\widetilde Y(p,v)=Y(p,p+v)$ and
applying the chain rule, we obtain
\begin{align*}
 (\nabla_XY)(p,p+v)
   ={}&X(p)\cdot\partial_p\widetilde Y
     +(X(p+v)-X(p))\cdot\partial_v\widetilde Y\\
     &-J_X(p+v)\widetilde Y,
\end{align*}
where $J_X$ denotes the Jacobian matrix of $X$. Since $X(p+v)-X(p)$
has zero constant term in $v$, this expression has order at least $d$.
Its homogeneous part of degree $d$ is
$s(p,v)T(p)+q(p,v)[X,T](p)$ for a scalar polynomial $s$ in $v$.
Indeed, the terms involving derivatives of $q$ are multiples of $T$,
and the remaining terms give $q(X\cdot\partial_pT-J_XT)$ at $p$.
The entire homogeneous part belongs to $H_d$ and is therefore parallel
to $T$. As $q\ne0$, we conclude that $[X,T]$ is parallel to $T$.
Upon replacing $p$ by $x$, we clear denominators and divide the two
components by their greatest common divisor. By the Leibniz rule,
multiplication by a nonzero rational function preserves the normalization
property, so the resulting primitive field has the required direction.

To recover this direction, take any seven linearly independent fields
of $\A$. They remain independent over $F_p$, whereas the vanishing of
the constant and linear Taylor terms of a linear combination imposes
only six homogeneous linear equations. A nonzero solution over $F_p$
therefore gives a nonzero field of order at least two. Any nonzero
coefficient vector of its initial term spans $F_p T(p)$. This calculation
requires only linear algebra and Taylor expansion through the largest
degree of the seven fields.
\end{proof}

If the rank is one, we divide the components of any nonzero generator
by their greatest common divisor. The resulting primitive field $V$
is parallel to every element of $\A$, so that~\eqref{eq:normalizer}
holds. We have thus reduced the study of infinite-dimensional algebras
for which \textup{(C1)} fails to the case of a common invariant direction.

\section{Invariant directions and adjoint orbits}\label{app:tangent}

We now consider the restrictions imposed by a common invariant direction
on the dimension of the Lie algebra $\A$. Let $R=\Q[x_1,x_2]$,
$F=\Q(x_1,x_2)$ and let $V$ be a nonzero polynomial vector field. We
denote by $K=\ker(V:F\to F)$ the field of rational first integrals of
$V$ and put $\T_V=RV$ and $I=\A\cap\T_V$. For a set $J$ of vector
fields parallel to $V$, we denote by $KJ$ its linear span over $K$ in
$FV$. In the study of the transverse quotient $\A/I$ and of the tangent
algebra $I$ we shall apply the same result on Lie algebras of vector
fields in one variable, but over different fields of constants.

\subsection{Lie algebras over a field of constants}

Let $D$ be a derivation of a field $E$ of characteristic zero and let
$k=\ker D$. We first recall the Wronskian criterion for linear
independence over $k$. For $f_1,\ldots,f_s\in E$ we have
\begin{equation}\label{eq:wronskian}
 \begin{gathered}
   f_1,\ldots,f_s\text{ are independent over }k\\
   \Longleftrightarrow\quad
   W_D(f_1,\ldots,f_s)=\det(D^{i-1}f_j)_{i,j=1}^s\ne0.
 \end{gathered}
\end{equation}
A linear dependence over $k$ gives the same dependence among the
columns of the determinant. Conversely, suppose that the determinant
vanishes. The assertion is immediate if $s=1$ or $f_1=0$. Otherwise,
writing $f_j=f_1(f_j/f_1)$ and applying the Leibniz rule, we obtain
\[
 W_D(f_1,\ldots,f_s)
 =f_1^s W_D\bigl(D(f_2/f_1),\ldots,D(f_s/f_1)\bigr).
\]
Indeed, multiplication by $f_1$ transforms the rows of derivatives by a
lower triangular matrix with diagonal entries $f_1$. After factoring
out its determinant, we expand the remaining determinant along the
column corresponding to $1$. By induction, a nontrivial linear
combination of the $D(f_j/f_1)$, $2\le j\le s$, with coefficients in
$k$ vanishes. The same combination of the $f_j/f_1$ belongs to $k$.
Multiplication by $f_1$ now gives the required dependence.

\begin{lemma}\label{lem:differential-line}
Let $M$ be a finite-dimensional $k$-subspace of $E$ closed under the
operation $\{f,g\}=fDg-gDf$. Then $\dim_k M\le3$.
\end{lemma}
\begin{proof}
Consider the formal Taylor expansion
\[
 T_D(f)=\sum_{n\ge0}\frac{D^nf}{n!}t^n\in E[[t]].
\]
By the Leibniz rule, $T_D$ preserves products. Moreover,
$T_D(Df)=T_D(f)'$. It follows that the $E$-linear span of the vector
fields $T_D(f)\partial_t$, $f\in M$, is a Lie algebra. If
$f_1,\ldots,f_s$ form a basis of $M$ over $k$, the matrix of the
derivatives of orders $0,\ldots,s-1$ of the series $T_D(f_j)$ at
$t=0$ has determinant $W_D(f_1,\ldots,f_s)$. By~\eqref{eq:wronskian}
this determinant is nonzero. Thus the corresponding vector fields are
linearly independent over $E$, and Lemma~\ref{lem:line-local} applied
over $E$ yields $s\le3$.
\end{proof}

\subsection{The transverse quotient and the tangent algebra}

The following identities describe the action of a vector field
normalizing the direction of $V$ on the field of first integrals and
on the vector fields parallel~to~$V$.

\begin{lemma}\label{lem:tangent-linearity}
The Lie bracket on $FV$ is $K$-bilinear. Two vector fields $fV,gV$,
where $f\ne0$, commute if and only if $g/f\in K$. If $[X,V]=a_XV$
for some $a_X\in F$, then $X(K)\subseteq K$ and
$[X,uZ]=X(u)Z+u[X,Z]$ for $u\in K$.
\end{lemma}
\begin{proof}
For $f,g\in F$ we have
\begin{equation}\label{eq:tangent-bracket}
 [fV,gV]=(fV(g)-gV(f))V.
\end{equation}
Since $V$ annihilates $K$, this expression is bilinear over $K$. For
$f\ne0$ the coefficient of $V$ equals $f^2V(g/f)$, which gives the
commutativity condition. If $u\in K$, then
$V(Xu)=X(Vu)-[X,V](u)=0$. The last identity follows from the Leibniz
rule.
\end{proof}

\begin{lemma}\label{lem:quotient}
Suppose that $V$ is primitive and satisfies~\eqref{eq:normalizer}.
Then $I$ is an ideal of $\A$, every $X\in\A$ preserves $K$, and the
quotient $\mathfrak q=\A/I$ is either of dimension at most three or
infinite-dimensional. If $K=\Q$, then $\dim\mathfrak q\le1$.
\end{lemma}
\begin{proof}
Since $V$ is primitive, $FV\cap R^2=RV$. Indeed, the denominator of a
rational multiplier in lowest terms must divide both components of $V$
if their products with the multiplier are polynomials. By
\eqref{eq:normalizer} and the Leibniz rule, each generator normalizes
$FV$. The Jacobi identity implies that the normalizer is a Lie algebra
and hence contains $\A$. Consequently $I=\A\cap FV$ is an ideal of
$\A$, and the invariance of $K$ follows from
Lemma~\ref{lem:tangent-linearity}.

If $\A\subseteq FV$, the quotient is zero. Otherwise we fix
$X\in\A$ transverse to $V$. Every $Y\in\A$ has a unique representation
$Y=fX+gV$, where $f,g\in F$. The coefficient of $X$ in $[Y,V]$ is
$-V(f)$ and must vanish. Thus $f\in K$. The map $Y\mapsto f$ has
kernel $I$, which proves the assertion for $K=\Q$.

In general, let $D=X|_K$. If $\tilde Y=\tilde fX+\tilde gV$, the
coefficient of $X$ in $[Y,\tilde Y]$ is
$fD\tilde f-\tilde fDf$. The field of constants of $D$ in $K$ is
precisely $\Q$. Indeed, a rational function annihilated by both $X$
and $V$ has both partial derivatives equal to zero since $X$ and $V$
are linearly independent over $F$. If the image of $\A$ in $K$ is
finite-dimensional, Lemma~\ref{lem:differential-line} therefore bounds
its dimension over $\Q$ by three.
\end{proof}

We next apply Lemma~\ref{lem:differential-line} to the coefficients of
tangent vector fields. In this case the field of constants is $K$.

\begin{lemma}\label{lem:tangent-small}
Let $L\subseteq FV$ be a finite-dimensional Lie algebra over $K$.
Then $\ell=\dim_K L\le3$, and the following assertions hold.
\begin{enumerate}[label=\textup{(\alph*)}]
\item If $\ell=1$, then $L$ is abelian.
\item If $\ell=2$, then $[L,L]=Ke$ for some $e\ne0$. The nonzero
      $K$-linear functional $a$ defined by $[Z,e]=a(Z)e$ has kernel $Ke$.
\item If $\ell=3$, then $L$ is simple over $K$.
\end{enumerate}
\end{lemma}
\begin{proof}
By~\eqref{eq:tangent-bracket}, the coefficients of the elements of $L$
satisfy the hypotheses of Lemma~\ref{lem:differential-line} with
$E=F$ and $D=V$. Hence $\ell\le3$. By
Lemma~\ref{lem:tangent-linearity}, the centralizer in $L$ of any
nonzero element $e$ is $Ke$. In dimension two the bracket of the two
basis elements is therefore nonzero and spans the derived algebra.
Taking this bracket for $e$, we obtain $\ker a=Ke$.

In dimension three, the action of $L$ on a one-dimensional ideal
would have a kernel of dimension at least two. This contradicts the
description of the centralizer of a generator of the ideal. If $L$
had a two-dimensional ideal, its derived algebra would be
one-dimensional by part~\textup{(b)} and would be an ideal of $L$ by
the Jacobi identity. This excludes all proper nonzero ideals.
\end{proof}

For the verification of \textup{(C2)} we have to compare linear
independence over $\Q$ with linear independence over $K$. The
distinction is essential since $K$ may contain nonconstant rational
functions.

\begin{lemma}\label{lem:tangent-obstruction}
Let $J\subseteq\T_V$ be a finite-dimensional Lie algebra over $\Q$.
Then $\dim_K KJ\le3$, with equality only if $\dim_{\Q}J=3$.
Consequently, if four $\Q$-linearly independent vector fields in $I$
have rank at least three over $K$, then $\A$ is infinite-dimensional.
This conclusion does not require~\eqref{eq:normalizer}.
\end{lemma}
\begin{proof}
The $K$-bilinearity of the bracket implies that $L=KJ$ is a
finite-dimensional Lie algebra over $K$. By
Lemma~\ref{lem:tangent-small}, $\dim_K L\le3$. Suppose that
$\dim_K L=3$, so that $L$ is simple.

To compare the two dimensions, we restrict the vector fields to a
formal integral curve of $V$. Choose $p\in\Q^2$ with $V(p)\ne0$ and
put $\tau(f)=\sum_{n\ge0}(V^nf)(p)t^n/n!$ for $f\in R$. The map
$\tau:R\to\Q[[t]]$ is a ring homomorphism and satisfies
$\tau(Vf)=\tau(f)'$. Thus $fV\mapsto\tau(f)\partial_t$ defines a Lie
algebra homomorphism on $J$. Let $P=\ker\tau$. The kernel of the Lie
algebra homomorphism is $N=J\cap PV$. Since $V(P)\subseteq P$, the
Leibniz rule and~\eqref{eq:tangent-bracket} imply
\[
 [P^i V,P^j V]\subseteq P^{i+j}V\qquad(i,j\ge1).
\]
Every polynomial in $P$ vanishes at $p$. Hence a polynomial in $P^m$
vanishes to order at least $m$ at $p$, and $\bigcap_{m\ge1}P^m=0$.
As $J$ is finite-dimensional, the descending sequence of subspaces
$J\cap P^m V$ stabilizes at zero. By the preceding inclusion, every
bracket of length $m$ in $N$ belongs to $J\cap P^m V$. It follows
that $N$ is nilpotent.

By $K$-bilinearity, $KN$ is a nilpotent ideal of $L$. Since $L$ is
nonabelian and simple, $KN=0$, and therefore $N=0$. The restriction to
the formal integral curve is thus injective on $J$. Applying
Lemma~\ref{lem:line-local} over $\Q$, we obtain $\dim_{\Q}J\le3$. The
opposite inequality follows from $\dim_K KJ=3$. Finally, if $\A$ were
finite-dimensional, we could apply the result to the Lie subalgebra
$J=I$, contradicting the two rank conditions in the statement.
\end{proof}

\subsection{Abelian ideals of finite codimension}\label{app:pbw}

It remains to examine the case where the tangent ideal is
infinite-dimensional over $\Q$ but has rank at most two over $K$.
We first establish a property of abelian ideals which depends only on
finite generation of the Lie algebra and finite codimension of the
ideal.

\begin{lemma}\label{lem:ideal-generators}
Let $\A$ be a Lie algebra generated over $\Q$ by $X_1,\ldots,X_r$,
and let $J$ be an infinite-dimensional abelian ideal of $\A$. Suppose
that $Y_1,\ldots,Y_m$ are representatives of a finite basis of $\A/J$.
Then there exist an index $i$ and an element $Z\in J$ such that the
family $(\ad_{Y_i}^j Z)_{j\ge0}$ is linearly independent over $\Q$.
\end{lemma}
\begin{proof}
Express the images of the generators $X_a$ and of the brackets
$[Y_i,Y_b]$ in the chosen basis of $\A/J$. Subtracting the corresponding
linear combinations of the $Y_i$ from these elements, we obtain a
finite set $S\subset J$ of remainders. Put $T_i=\ad_{Y_i}|_J$ and let
$W$ be the linear span of all products of the operators $T_i$ applied
to elements of $S$, including the empty product.

We claim that $W=J$. Indeed, the space $\Span\{Y_i\}+W$ contains the
generators and is closed under the Lie bracket, since $[W,W]=0$,
$[Y_i,W]\subseteq W$ and the remainders of all $[Y_i,Y_b]$ belong to
$W$. Thus this space coincides with $\A$. Its intersection with $J$
is $W$ by the linear independence of the images of the $Y_i$ in
$\A/J$.

By the Jacobi identity, $[T_i,T_b]=\ad_{[Y_i,Y_b]}|_J$. As $J$ is
abelian, the remainder in $[Y_i,Y_b]$ acts trivially on $J$. Hence
$[T_i,T_b]$ is a rational linear combination of the operators $T_k$.
It follows that
\[
 J=\sum_{s\in S}\Q[T_1]\cdots\Q[T_m]s.
\]
Indeed, for $i>b$ we replace two adjacent factors $T_iT_b$ by
$T_bT_i+[T_i,T_b]$. The first term decreases the number of inversions
by one, whereas the commutator gives products of smaller length.
Induction on the length and, for a fixed length, on the number of
inversions proves the formula.

Suppose now that $(T_i^j Z)_{j\ge0}$ is linearly dependent for every
$i$ and every $Z\in J$. The first dependence relation expresses one
iterate in terms of its predecessors. All subsequent iterates then
belong to the same finite-dimensional subspace. Thus $\Q[T_i]Z$ is
finite-dimensional, and applying this observation to a basis of any
finite-dimensional subspace $U\subseteq J$ shows that $\Q[T_i]U$ is
also finite-dimensional. Starting with $\Span S$ and applying these
operations successively for $i=m,\ldots,1$, we conclude that $J$ is
finite-dimensional, contrary to the hypothesis.
\end{proof}

\begin{proposition}\label{prop:foliation-structural}
Let $\A$ be generated over $\Q$ by finitely many polynomial vector
fields on the plane normalizing a primitive direction $V$.
If $I=\A\cap\T_V$ is infinite-dimensional and $\A/I$ is
finite-dimensional, then \textup{(C2)} or \textup{(C3)} holds.
\end{proposition}
\begin{proof}
Put $K=\ker V$ in $\Q(x_1,x_2)$ and $L=KI$. If $\dim_K L\ge3$, we
can choose three elements of $I$ linearly independent over $K$.
Since $I$ is infinite-dimensional over $\Q$, we can choose a fourth
element outside their rational span. These four vector fields satisfy
\textup{(C2)}.

Suppose that $I$ contains an abelian ideal $J$ of $\A$ such that
$\dim_{\Q}(I/J)<\infty$. Then $J$ is infinite-dimensional and has
finite codimension in $\A$. Lemma~\ref{lem:ideal-generators} yields
$X\in\A$ and $Z\in J$ for which the iterates $\ad_X^jZ$ are linearly
independent. Since $Z$ and $[X,Z]$ belong to $J$, they are parallel
and commute. This proves \textup{(C3)}. In particular, if
$\dim_K L=1$, we may take $J=I$.

It remains to consider the case $\dim_K L=2$. By
Lemmas~\ref{lem:tangent-linearity} and~\ref{lem:tangent-small},
$[L,L]=K[I,I]$ is one-dimensional over $K$. Choose $0\ne E\in[I,I]$
and write $[Y,E]=a(Y)E$ for $Y\in L$, where $\ker a=KE$. If
$a(Y)\notin\Q$ for some $Y\in I$, then
\[
 \ad_Y^j E=a(Y)^j E\qquad(j\ge0),
\]
because $Y$ annihilates $K$. Every nonconstant rational function in
$\Q(x_1,x_2)$ is transcendental over $\Q$. Consequently, the iterates
are linearly independent over $\Q$. Moreover, $E$ annihilates $a(Y)$,
so $E$ and $[Y,E]$ commute and are parallel. We again obtain
\textup{(C3)}.

Finally, if $a(I)\subseteq\Q$, the kernel $J=I\cap KE$ of the
restriction of $a$ to $I$ has codimension at most one in $I$.
It is abelian by $K$-bilinearity. Every element of $\A$ preserves
$K$ by Lemma~\ref{lem:quotient} and normalizes $[I,I]$ by the Jacobi
identity. It therefore normalizes $KE=K[I,I]$. Thus $J$ is an ideal
of $\A$, and the preceding argument for an abelian ideal of finite
codimension applies.
\end{proof}

\subsection{Transverse restriction of an adjoint orbit}\label{app:slice}

To verify \textup{(C3)} we have to decide whether the iterates
$\ad_X^j Z$ are linearly independent. We shall reduce this problem to
a computation with univariate polynomials by restricting one component
of each vector field to a transverse coordinate line.

Let $X,Z\in\A$ satisfy \eqref{eq:orbit-certificate}, where $Z\ne0$.
We choose the order $u,v$ of the coordinates so that
\[
 Z=P\partial_u+Q\partial_v,\qquad X=R\partial_u+S\partial_v,
 \qquad P\ne0.
\]
For $H\in\Q[u,v]$ we denote the restriction of $H$ to the line $u=c$
by $H_c(t)=H(c,t)$. We choose $c\in\Q$ such that $p=P_c\ne0$.
It suffices to consider $c=0,\ldots,\deg_u P$. Indeed, regarding $P$
as a polynomial in $v$, we see that at least one of its coefficients
is a nonzero polynomial in $u$ of degree at~most~$\deg_u P$.

\begin{proposition}\label{prop:transverse-slice}
For any such choice of $c$, let
\begin{equation}\label{eq:slice-operator}
 T=\lambda(t)\frac{d}{dt}+\alpha(t),\qquad
 \lambda=\frac{(PS-RQ)_c}{p},\qquad
 \alpha=\frac{(R Z(P)-P Z(R))_c}{p^2}.
\end{equation}
Then $T^jp\in\Q[t]$ for all $j\ge0$, and the families
$(\ad_X^j Z)_{j\ge0}$ and $(T^jp)_{j\ge0}$ satisfy the same linear
relations over $\Q$.
\end{proposition}

\begin{proof}
The first identity gives $[X,Z]=aZ$ for some
$a\in\Q(u,v)$. The second gives $0=[Z,aZ]=Z(a)Z$, whence $Z(a)=0$.
Let $M$ denote the vector space of polynomial
fields $W$ which are parallel to $Z$ and commute with it. A polynomial
field belongs to $M$ if and only if it is of the form $W=fZ$, where
$f\in\Q(u,v)$ and $Z(f)=0$. For such a field we obtain
\[
 [X,W]=(X(f)+af)Z,\qquad Z(X(f))=X(Z(f))-aZ(f)=0.
\]
Consequently, $M$ is invariant under $\ad_X$ and, since $Z\in M$,
contains all the iterates $\ad_X^j Z$.

We first prove that the linear map $\pi:M\to\Q[t]$ defined by
$\pi(W)=G_c$, where $G=W(u)$, is injective. Since $PW=GZ$, the
relation $[Z,W]=0$ implies $PZ(G)=GZ(P)$, or equivalently,
\begin{equation}\label{eq:slice-pde}
 P^2 G_u+PQ G_v=G Z(P).
\end{equation}
Suppose that $G_c=0$ and $G\ne0$. We can then write $G=(u-c)^m H$
with $m\ge1$ and $H_c\ne0$. Comparing the coefficients of
$(u-c)^{m-1}$ in \eqref{eq:slice-pde}, we obtain $m p^2 H_c=0$,
contrary to our choice of $c$ and $H$. Hence $G=0$, and $PW=GZ$
implies $W=0$.

It remains to determine the operator induced by $\ad_X$ on $\pi(M)$.
We have $[X,W](u)=R G_u+S G_v-W(R)$. Eliminating $G_u$ by means of
\eqref{eq:slice-pde} and taking into account that $P W(R)=G Z(R)$,
we obtain
\[
 P^2[X,W](u)=P(PS-RQ)G_v+(R Z(P)-P Z(R))G.
\]
Restriction to $u=c$ followed by division by $p^2$ in $\Q(t)$ gives
$\pi([X,W])=T\pi(W)$. Since $\pi(Z)=p$, it follows by induction that
$T^jp=\pi(\ad_X^jZ)\in\Q[t]$. The assertion concerning the linear
relations now follows from the injectivity~of~$\pi$.
\end{proof}

The operator $T$ need not preserve the whole polynomial ring $\Q[t]$.
For the vector fields in Example~\ref{sec:examples}, restriction to
$x=0$ gives
$p=(1-t^2)^2$ and $T=d/dt+t-p'/p$. Although $T(1)$ has poles at
$t=\pm1$, the identity $T(pg)=p(g'+tg)$ holds for every
$g\in\Q[t]$. Thus in this example the ideal $p\Q[t]$ is invariant
under $T$.

\subsection{Linear independence of the univariate iterates}\label{app:orbits}

To complete the verification of \textup{(C3)}, we determine how many
iterates of $p$ suffice to decide linear independence.
Let $T=\lambda(t)d/dt+\alpha(t)$, where $\lambda,\alpha\in\Q(t)$,
and assume that $p\in\Q[t]\setminus\{0\}$ and $T^jp\in\Q[t]$ for all
$j\ge0$, as in Proposition~\ref{prop:transverse-slice}.

For a nonzero rational function $r=A/B$ we put
$\deg_\infty r=\deg A-\deg B$ and set $\deg_\infty0=-\infty$.
Denoting by $[t^k]r$ the coefficient of $t^k$ in the Laurent expansion
of $r$ at infinity, we define
\[
 s=\max\{0,\deg_\infty\lambda-1,\deg_\infty\alpha\},\quad
 a=[t^{s+1}]\lambda,\qquad b=[t^s]\alpha.
\]
By the choice of $s$, each of the coefficients $a$ and $b$ is either
zero or the ratio of the leading coefficients of the corresponding
numerator and denominator.

\begin{proposition}\label{prop:polynomial-orbit}
The following procedure decides whether $(T^jp)_{j\ge0}$ is linearly
independent over $\Q$.
\begin{enumerate}
\item If $s=0$, the family is linearly dependent.
\item If $s>0$ and the equation $an+b=0$ has no solution in
$\Z_{\ge0}$, the family is linearly independent.
\item If $s>0$ and the equation has a solution $N\in\Z_{\ge0}$,
then $N$ is unique. The family is linearly independent if and only if
$p,Tp,\ldots,T^{N+1}p$ are linearly independent. This condition can be
checked by Gaussian elimination over $\Q$ on the matrix whose columns
are the coefficient vectors of these polynomials in the monomial basis.
\end{enumerate}
\end{proposition}
\begin{proof}
Let $f$ be a polynomial of degree $n$ with leading coefficient $d$.
By considering the terms of highest degree in $\lambda f'$ and
$\alpha f$, we obtain
\[
 \deg_\infty(Tf)\le n+s,\qquad [t^{n+s}]Tf=d(an+b).
\]
For $s=0$ the degrees of all nonzero iterates are bounded by $\deg p$,
which proves the first assertion.

Suppose now that $s>0$. Since $(a,b)\ne(0,0)$, the equation $an+b=0$
has at most one solution. If the iterates are linearly dependent, the
first dependence relation expresses an iterate in terms of its
predecessors. Their span is invariant under $T$ and hence contains the
entire orbit.

Choose a polynomial $f$ of maximal degree $n$ in this finite-dimensional space.
Since $Tf$ belongs to the same space and $n+s>n$, the coefficient
of $t^{n+s}$ in $Tf$ vanishes. Hence $an+b=0$. This proves the
second assertion. In the third case $n=N$, so
the dimension of the span is at most $N+1$. The first $N+2$
iterates are therefore dependent. Conversely, any dependence among
them is also a dependence of the entire family.
\end{proof}

The dimension bound $N+1$ is sharp. Indeed, for $T=t^2d/dt-Nt$,
where $N\in\Z_{\ge0}$, we have $T(t^j)=(j-N)t^{j+1}$. Thus the
iterates of $1$ span a space of dimension $N+1$. The existence of a
nonnegative integral root alone does not imply finite dimensionality.
For instance, for $T=t^3d/dt-2t^2+t$ the root is $N=2$, whereas
$T^2(1)=-3t^3+t^2$ already has degree greater than $N$.

\subsection{Invariance of the four tests}\label{app:invariance}

Both the local expansion in \textup{(C1)} and the transverse
restriction in \textup{(C3)} involve a choice of coordinates. We now
examine the effect of a polynomial change of coordinates on all four
conditions.

\begin{proposition}\label{prop:invariance}
Let $\varphi$ be a polynomial automorphism of the plane over $\Q$.
Each certificate for $\A$ yields a certificate of the same type for
$\varphi_*\A$.
\end{proposition}
\begin{proof}
On functions we define $\varphi_* f=f\circ\varphi^{-1}$ and on vector
fields we define $\varphi_*$ by conjugation with this map. It follows
that $\varphi_*$ preserves Lie brackets and satisfies
$\varphi_*(fX)=(\varphi_*f)\varphi_*X$. Applying the chain rule to
$\varphi^{-1}\circ\varphi$ shows that the Jacobian determinant of
$\varphi$ is a unit in the polynomial ring and hence a nonzero rational
constant. Consequently,
\[
 \det(\varphi_*X,\varphi_*Y)
   =(\det d\varphi)\,\varphi_*\det(X,Y).
\]

For \textup{(C1)} we take the point $\varphi(p)$ and the line
$d\varphi_p(\tau)$. To verify the conditions on the initial parts,
put $L=d\varphi_p$ and let $g=X^{(p)}$ have degree $d$. Substituting
$\varphi^{-1}(\varphi(p)+w)=p+L^{-1}w+\text{terms of degree }\ge2$
into the expression for $\varphi_*X$, we obtain $Lg(L^{-1}w)$ as its
initial part at $\varphi(p)$. In particular, the order remains equal
to $d$. Composing the adapted linear coordinates with $L^{-1}$ gives
the same symbol data for the transformed fields.

If the components of $\varphi_*V$ had a nonconstant common factor,
application of the inverse automorphism would give a nonconstant
common factor of the components of $V$. Thus $\varphi_*$ preserves
primitivity. It also maps $\T_V$ onto $\T_{\varphi_*V}$ and the
field of constants of $V$ onto that of $\varphi_*V$. It follows
that both ranks in \textup{(C2)} are preserved. In \textup{(C4)}
the normalization condition and linear independence modulo $\T_V$
are preserved as well.

For \textup{(C3)}, both identities in \eqref{eq:orbit-certificate}
are preserved. Linear independence is preserved as well, since
\[
 \varphi_*(\ad_X^j Z)=\ad_{\varphi_*X}^j(\varphi_*Z).
\]
The image of the original transverse line need not be a line. We
therefore apply Proposition~\ref{prop:transverse-slice} to the
transformed pair to choose a transverse coordinate line and obtain
the corresponding finite test. Applying the same argument to
$\varphi^{-1}$ proves the converse in each case.
\end{proof}

Although the existence of a certificate of each type is invariant,
the type of the first certificate found by the enumeration may depend
on the choice of coordinates.

\section[Algorithms for the computation of the Lie algebra]{Algorithms for the computation\\of the Lie algebra}\label{sec:procedure}

\subsection{Verification of the four conditions}\label{sec:verify}

We first describe how to verify the data associated with
\textup{(C1)--(C4)} by rational arithmetic. Throughout this section
the fields required to belong to $\A$ are obtained by evaluating the
specified linear combinations of Lie words. In particular, the
verification does not require a test for membership of an arbitrary
polynomial vector field in $\A$.

\paragraph{Condition \textup{(C1)}.}
At the specified rational point $p$ we compute the initial components
$g,h$ of the two fields and check that both fields are nonzero and
have order at least two. Denote the displacement coordinates by
$x_1,x_2$. For the line $x_1=0$ we take $z=x_2$, $y=x_1$.
Any other line has the equation $x_2=sx_1$. We represent the slope
by a monic polynomial $f\in\Q[t]$ of positive degree and compute with
$z=x_1$, $y=x_2-tx_1$ in the algebra $B_f=\Q[t]/(f)$.

For each of the two proposed weights we check that all terms of lower
weight vanish in $B_f$. We also check that at least one component of
$\mathbf b(g,h)$ is a unit. This ensures that the proposed symbols
are nonzero at every root of $f$. To verify the second condition
in~\eqref{eq:witness}, denote by $m_a$ multiplication by $a$ on
the rational vector space $B_f$ and compute
\begin{equation}\label{eq:detcheck}
 H(J)=\det(m_\kappa+Jm_\lambda)\in\Q[J],\qquad
 \kappa=\kappa(g,h),\quad \lambda=\lambda(g).
\end{equation}
For an integer $j$, $H(j)\ne0$ if and only if $\kappa+j\lambda$ is
a unit in $B_f$. Hence we have to check that $H$ is nonzero and has
no nonnegative integral root. After testing $J=0$ and clearing
denominators, it suffices to test the positive divisors of the
nonzero constant term. For $x_1=0$ the same computation is carried
out~over~$\Q$.

If these tests succeed, evaluation at any root of $f$ gives a
witness. Conversely, for a witness of algebraic slope $s$ one can
take the minimal polynomial of $s$. In this case $B_f$ is a field
and all the required nonzero elements are units. Thus there is no
need to check the irreducibility of a polynomial supplied for the
verification.

\paragraph{Conditions \textup{(C2)} and \textup{(C4)}.}
Primitivity can be checked by computing a polynomial greatest common
divisor. For \textup{(C2)} we verify the four identities specifying the
products $f_iV$ and their linear independence over $\Q$ by coefficient
comparison. By~\eqref{eq:wronskian}, the rank over $K$ is at least
three if and only if the Wronskian with respect to $V$ of some three
multipliers is nonzero. Thus we need not compute a generator of $K$.
If a common factor has been removed from a field $W=hV\ne0$, we
replace $f_iW$ by $(hf_i)V$. Both ranks are preserved since $W$
and $V$ have the same field of constants. For \textup{(C4)} we
check~\eqref{eq:normalizer} and the linear independence over $\Q$
of the four determinants $\det(V,Y_i)$. Indeed, the kernel of
$Y\mapsto\det(V,Y)$ on $\A$ is $I$.

\paragraph{Condition \textup{(C3)}.}
We check that $Z\ne0$ and verify both identities
in~\eqref{eq:orbit-certificate}. We then check the transverse line
and compute $p,T$ as in Proposition~\ref{prop:transverse-slice}.
Proposition~\ref{prop:polynomial-orbit} gives a finite test of linear
independence, including the case where $T$ acts by multiplication.

The following result gives the computational form of
Proposition~\ref{prop:foliation-structural}.
\begin{theorem}\label{thm:foliation-decision}
Let $V$ be a given primitive field satisfying~\eqref{eq:normalizer}
and suppose that $\A/I$ is finite-dimensional. There exists an
algorithm which terminates with a basis of $I$ or a certificate of
type \textup{(C2)} or \textup{(C3)} for $\A$.
\end{theorem}
\begin{proof}
We compute the spaces~\eqref{eq:closure} and after each step verify
one further candidate in an effective enumeration of the data for
\textup{(C2)} and \textup{(C3)}. If $I$ is finite-dimensional, so is
$\A$. Upon stabilization we compute the kernel of $Y\mapsto\det(V,Y)$
on the resulting basis by Gaussian elimination. If $I$ is
infinite-dimensional, Proposition~\ref{prop:foliation-structural}
ensures that one of the enumerated candidates will pass the
verification. Since $\dim(\A/I)<\infty$, either certificate implies
that $\dim I=\infty$.
\end{proof}

\begin{proof}[Proof of Theorem~\ref{thm:criterion}]
By Lemma~\ref{lem:chain} and the Taylor expansion of the bracket,
\textup{(C1)} gives fields of strictly increasing orders.
Condition \textup{(C2)} implies infinite dimension by
Lemma~\ref{lem:tangent-obstruction}. In \textup{(C3)} the algebra
contains the entire linearly independent family. In \textup{(C4)}
the conclusion follows from Lemma~\ref{lem:quotient}.

Conversely, suppose that $\dim\A=\infty$ and \textup{(C1)} fails.
Theorem~\ref{prop:generic} and the rank-one case considered immediately
after its proof give a primitive field $V$ satisfying~\eqref{eq:normalizer}.
If $\dim(\A/I)=\infty$, four independent cosets give \textup{(C4)}.
Otherwise $I$ is infinite-dimensional and
Proposition~\ref{prop:foliation-structural} gives \textup{(C2)} or
\textup{(C3)}. The verification procedures above establish the
effectiveness assertion. Invariance follows from
Proposition~\ref{prop:invariance}.
\end{proof}

\subsection{Arbitrary polynomial generators}

We denote the general algorithm by \textit{LieClosure}. Let $C_k$ be
the $k$th candidate in a fixed enumeration of the data for all four
conditions. For instance, we can encode integers, lists and finite
expressions by binary strings, ordered first by length and then
lexicographically. Incorrectly formed expressions fail the verification.
The procedure \textit{Basis} uses the monomial coefficients of the
components of the vector fields. The procedure \textit{Verify}
performs the test indicated by the type of the candidate, as described
in Sect.~\ref{sec:verify}.

\begin{procedure}{LieClosure}{$(X_1,\ldots,X_r)$}\label{alg:general}
\kw{Input} \quad Polynomial vector fields in two variables with rational coefficients.\par
\kw{Output} \quad A basis of their Lie algebra or a certificate of infinite dimension.\par
\stepcode{$B\gets\varnothing$, $D\gets\{X_1,\ldots,X_r\}$, $k\gets1$}
\stepcode{\kw{loop}}
\stepcode[1.2]{$B'\gets\textit{Basis}(B\cup D)$}
\stepcode[1.2]{\kw{if} $|B'|=|B|$ \kw{then return} $B'$}
\stepcode[1.2]{\kw{if} $\textit{Verify}(C_k,X_1,\ldots,X_r)$ \kw{then return} $C_k$}
\stepcode[1.2]{$B\gets B'$}
\stepcode[1.2]{$D\gets\{[X_i,Y]\mid 1\le i\le r,\ Y\in B\}$}
\stepcode[1.2]{$k\gets k+1$}
\stepcode{\kw{end loop}}
\end{procedure}

\begin{proof}[Proof of Theorem~\ref{thm:main}]
For $n=1$, Theorem~\ref{thm:line} gives a basis of $L_3=\A$ or four
independent Lie words of length at most three. For $n=2$, in the $k$th
iteration of Algorithm~\ref{alg:general}, the sets $B$ and $B'$ in
line~4 are bases of $L_{k-1}$ and $L_k$, respectively. Hence the
dimension test detects stabilization, including the case of an empty
input. If the algebra is infinite-dimensional, Theorem~\ref{thm:criterion}
guarantees the existence of a finite certificate. Its encoding occurs
in the enumeration and its verification in line~5 terminates.
Each iteration consists of finitely many rational operations. This
proves both the correctness and the termination of the algorithm.
\end{proof}

\subsection{Homogeneous generators}\label{app:homogeneous}

If each of the given vector fields is homogeneous, we can use
Theorem~\ref{thm:dichotomy} to determine how many homogeneous components
of $\A$ have to be computed. The degrees of the generators need not
coincide. We discard zero generators and return the zero algebra if none
remain. We first explain how to account for all affine fields in
$\A$, including those obtained by taking brackets.

Let $H$ be the Lie algebra generated by the input fields of degrees
zero and one. For a graded algebra $H$ of affine fields, denote by
$M(H)$ the smallest vector space containing all the input fields and
invariant under $\ad_X$ for each $X\in H$. Since bracketing with an
affine field does not increase the degree, we obtain $M(H)$ by
successive linear algebra computations in the space of fields of degree
at most the largest input degree. Moreover, $M(H)$ is graded, since
we can use a homogeneous basis of $H$ in these computations.

We replace $H$ by the Lie algebra generated by $H+M(H)_{\le1}$ and
repeat this procedure until $H$ stabilizes. The Lie algebra of affine
fields on the plane has dimension six, so at most six strict inclusions
are possible. Denote the resulting algebra by $H_*$, choose a homogeneous
basis $S$ of $M(H_*)_{\ge2}$ and let $B$ be the Lie algebra generated
by $S$. We claim that
\[
 \A=H_*\oplus B
\]
as vector spaces. Indeed, $[H_*,S]\subseteq H_*+\Span S$. Using the
Jacobi identity and induction on the length of a Lie word in $S$, we
obtain $[H_*,B]\subseteq H_*+B$. Thus $H_*+B$ is a Lie subalgebra of
$\A$ containing all the generators. The sum is direct since the
homogeneous components of $B$ have degree at least two.

If the elements of $S$ commute pairwise, the union of a basis of $H_*$
and $S$ is a basis of $\A$. Otherwise, choose $g,g'\in S$ such that
$Z=[g,g']\ne0$ and apply Theorem~\ref{thm:dichotomy}. If one of
$g,g',Z$ is purely radial, it suffices to test the ordered pairs of
distinct members of this triple along any rational line through the
origin. In the remaining case, we examine the lines in
$T_g\cup T_{g'}$ until we obtain a witness or a bounded pair.
A witness gives a certificate of type \textup{(C1)} at the origin.

To determine the nonvertical lines, we factor $h_g(1,t)$ and
$h_{g'}(1,t)$ over $\Q$. For each irreducible factor $f$ we carry
out the computations in $\Q[t]/(f)$. The results are the same for
all conjugate slopes, and an element of this field is rational if and
only if its representative of degree less than $\deg f$ is constant.
We treat the vertical line separately whenever it belongs to
$T_g\cup T_{g'}$.

For completeness, the required factorizations can be obtained by
rational arithmetic alone. After clearing denominators and taking the
primitive part, we may restrict the search to integral factors by
Gauss's lemma. For a polynomial of degree $d$, we choose $d$ distinct
integers at which it does not vanish. Any proper factor of positive
degree has degree less than $d$ and its values at the chosen integers
divide the respective polynomial values. We interpolate the finitely
many choices of signed divisors, test the resulting candidates by exact
division and repeat the procedure for each factor of a nontrivial
factorization.

Suppose now that we have obtained a bounded pair with bound $B_0$
given by~\eqref{eq:bound}, and set $N=\lfloor B_0\rfloor+1$. Any
element of $S$ of degree greater than $N$ yields a witness together
with one member of the pair. If there is no such element, we compute
the homogeneous components $B_d$ of $B$ successively for
$2\le d\le2N-1$. Expressing the Lie words as linear combinations of
right-nested brackets gives the recurrence
\begin{equation}\label{eq:homogeneous-recursion}
 B_d=\Span\{s\in S:\deg s=d\}+\sum_{s\in S}[s,B_{d-\deg s+1}],
 \qquad B_e=0\quad(e<2).
\end{equation}
As soon as $B_d\ne0$ for some $d>N$, we obtain a witness by applying
Theorem~\ref{thm:dichotomy} to a nonzero element of $B_d$ and the
bounded pair. If all components with $N<d\le2N-1$ vanish, then
$\bigoplus_{d=2}^N B_d$ is closed under the Lie bracket, since the
bracket of two fields of degrees at most $N$ has degree at most
$2N-1$. This sum contains $S$ and hence coincides with $B$. Adjoining
a basis of $H_*$ to the computed bases of $B_2,\ldots,B_N$ gives a
basis of $\A$.

\begin{procedure}{HomogeneousLieClosure}{$(X_1,\ldots,X_r)$}\label{alg:hom}
\kw{Input} \quad Homogeneous polynomial vector fields in two variables over $\Q$.\par
\kw{Output} \quad A basis of their Lie algebra or a certificate of type \textup{(C1)}.\par
\stepcode{$\mathcal X\gets\{X_1,\ldots,X_r\}\setminus\{0\}$}
\stepcode{\kw{if} $\mathcal X=\varnothing$ \kw{then return} $\varnothing$}
\stepcode{$H\gets\operatorname{Lie}\langle X\in\mathcal X\mid\deg X\le1\rangle$}
\stepcode{\kw{repeat}}
\stepcode[1.2]{$H_*\gets H$}
\stepcode[1.2]{$M\gets M(H_*)$}
\stepcode[1.2]{$H\gets\operatorname{Lie}\langle H_*+M_{\le1}\rangle$}
\stepcode{\kw{until} $H=H_*$}
\stepcode{$S\gets$ a homogeneous basis of $M_{\ge2}$}
\stepcode{\kw{if} $[g,g']=0$ for all $g,g'\in S$ \kw{then return} $\textit{Basis}(H_*)\cup S$}
\stepcode{Choose $g,g'\in S$ with $Z=[g,g']\ne0$.}
\stepcode{\kw{if} $h_g h_{g'}h_Z=0$ \kw{then} $\mathcal L\gets\{x_1=0\}$ \kw{else} $\mathcal L\gets T_g\cup T_{g'}$}
\stepcode{Examine the lines in $\mathcal L$ until a witness or a bounded pair is found.}
\stepcode{\kw{if} a witness is found \kw{then return} the corresponding certificate}
\stepcode{$N\gets\lfloor B_0\rfloor+1$, where $B_0$ is the bound of the pair found in line~13.}
\stepcode{\kw{if} some $s\in S$ has degree greater than $N$ \kw{then return} the certificate obtained from $s$ and the pair}
\stepcode{\kw{for} $d=2,\ldots,2N-1$ \kw{do}}
\stepcode[1.2]{Compute a basis of $B_d$ by~\eqref{eq:homogeneous-recursion}.}
\stepcode[1.2]{\kw{if} $d>N$ and $B_d\ne0$ \kw{then return} the certificate obtained from a nonzero basis element}
\stepcode{\kw{end for}}
\stepcode{\kw{return} the union of bases of $H_*,B_2,\ldots,B_N$}
\end{procedure}

For both algorithms we can retain the expressions for the basis
elements as linear combinations of Lie words at each elimination step.
Thus all fields used in a certificate can be expressed in terms of the
original generators. For homogeneous input the bound obtained in
line~15 of Algorithm~\ref{alg:hom} replaces the enumeration of
candidates by computations in finitely many homogeneous components.

\section{Examples}\label{sec:worked}

In this section we illustrate the two algorithms and discuss the
conditions which enter the proof of Theorem~\ref{thm:criterion}.
We begin with two examples for which the dimension can be determined
directly from the commutators. We then consider three applications
and compare the criterion with the test based on Newton polytopes.

\begin{example}\label{ex:degrees}
\emph{(Quadratic generators)} The degree bound in Algorithm~\ref{alg:hom} depends on the coefficients of the
generators. To see why this dependence is necessary, consider the
quadratic fields
\[
 X=x^2\partial_x,\qquad Y_a=y(ax\partial_x-y\partial_y),\qquad a\in\Q .
\]
Writing $B_j=x^2y^j\partial_x$ for $j\ge0$, we have $B_0=X$ and
\[
 [Y_a,B_j]=(a-j)B_{j+1},\qquad [B_i,B_j]=0 .
\]
For $a=N\in\Z_{\ge0}$ the first relation generates $B_1,\ldots,B_N$
and gives $[Y_N,B_N]=0$. Consequently, $Y_N,B_0,\ldots,B_N$ form a
basis of the generated algebra. Its dimension and the maximal degree
of its elements are both $N+2$. For all other values of $a$, the
iterates $\ad_{Y_a}^j X$ are nonzero multiples of the respective $B_j$
and are therefore linearly independent. Thus the degrees of the two
generators alone give no upper bound on the dimension even when it is
finite.
\end{example}

\begin{example}\label{sec:examples}
\emph{(An adjoint orbit)} We illustrate the role of \textup{(C3)} by considering the two fields
\[
 X=(xy-y^3+3y)\partial_x+\partial_y,\qquad
 Z=(x-y^2+1)^2\partial_x.
\]
The change of coordinates $(x,y)\mapsto(s,y)$, where $s=x-y^2+1$,
transforms them into $X=\partial_y+sy\partial_s$ and $Z=s^2\partial_s$.
For any $g\in\Q[y]$ we obtain
\[
 [X,g(y)Z]=(g'(y)+yg(y))Z .
\]
Starting with $g=1$, we obtain polynomials of successive degrees
$0,1,\ldots$, which form a basis of $\Q[y]$. Since the fields in
$\Q[y]Z$ commute, it follows that $\A=\Q X\oplus\Q[y]Z$ and that
$X,Z$ satisfy \textup{(C3)}. In the original coordinates we may take
$x=0$ as the transverse line, since $Z(x)(0,t)=(1-t^2)^2$.

We next show that none of the other three conditions holds. Every
field with a nonzero coefficient of $X$ has order zero at every point,
as is seen from its $y$-component. At a point $(s_0,y_0)$, put
$v_s=s-s_0$ and $v_y=y-y_0$. The initial part of a nonzero field
$g(y)Z$ is a scalar multiple of $v_y^j\partial_s$ if $s_0\ne0$ and
of $v_s^2v_y^j\partial_s$ if $s_0=0$, where $j=\ord_{y_0}g$.
In either case all these initial parts commute, which excludes
\textup{(C1)}.

If two fields are parallel and one has a nonzero coefficient of $X$,
comparison of their $y$-components shows that they are proportional
over $\Q$. All remaining parallel fields belong to $\Q[y]Z$ and have
rank at most one over the field of constants $\Q(y)$ of $\partial_s$.
This excludes \textup{(C2)}. Finally, if $\A$ normalizes the direction
of $V$, then
\[
 [yZ,V]-y[Z,V]=-V(y)Z
\]
is parallel to $V$. Thus $V(y)=0$, since otherwise $V$ would be
parallel to $Z$ and would annihilate $y$ as well. The quotient by
the ideal of fields in this direction has dimension one. Consequently
\textup{(C4)} also fails.
\end{example}

\begin{example}\label{ex:kinetic}
\emph{(Moments of the Vlasov equation)} For a smooth compactly supported density $\rho$ on the phase plane,
write $M_f=\int f\rho\,dq\,dp$. The Vlasov bracket satisfies
$\{M_f,M_g\}_{\mathrm V}=M_{\{f,g\}}$, where
$\{f,g\}=f_qg_p-f_pg_q$~\cite{GBT,CP}. Suppose the weights span a
finite-dimensional space closed under this bracket. The moments of
a basis then form a closed system for any Hamiltonian depending only
on these moments. Since $f\mapsto X_f=\{f,\cdot\}$ is a Lie homomorphism
with kernel the constants, Theorem~\ref{thm:main} decides whether
a given finite set in $\Q[q,p]$ lies in such a space. Consider
\[
 F=q^2,\qquad G=p^2+2a(q)p+b(q),\qquad a,b\in\Q[q].
\]
A finite closure exists \emph{if and only if $b-a^2$ is at most quadratic}.
Indeed, put $P=p+a(q)$ and $V=b-a^2$. Then $\{q,P\}=1$ and $G=P^2+V$.
If $V$ is at most quadratic, the polynomials of total degree at most
two in $q,P$ form a closed space.

For $d=\deg V\ge3$ we obtain a certificate from three brackets.
\[
 D=\tfrac14\{F,G\}=qP,\quad
 W=2G-\{D,G\}=2V+qV',\quad J=\tfrac12\{W,G\}=W'P.
\]
Set $A=W'$, $X=-X_J$ and $Z=X_W=A\partial_p$. The fields
$h(q)\partial_p$ commute and satisfy $[X,h(q)\partial_p]=(Ah)'\partial_p$.
On $p=0$ the orbit starts at $A$ of degree $d-1$ and each step raises
the degree by $d-2$. This gives \textup{(C3)}.

For example, take $a=q^2$ and $b=\alpha q^4$ with $\alpha\in\Q$.
At $\alpha=1$ the three weights $F,D,G$ close. For the Hamiltonian
$M_G$ the moment equations are
\[
 \dot M_F=4M_D,\qquad \dot M_D=2M_G,\qquad \dot M_G=0 .
\]
For every $\alpha\ne1$ the brackets of $F,G$ generate infinitely many
independent~weights.
\end{example}

\begin{example}\label{ex:pop}
\emph{(A birth--death process with immigration)} In a population of size $n$, let the rates of birth, death and immigration
be $n\lambda(t),n\mu(t),\gamma(t)$, respectively. Write $x=z-1$. The
probability generating function $G=\mathbb E[z^{n(t)}]$ satisfies~\cite{GN}
\[
 \partial_tG=(\lambda x^2+(\lambda-\mu)x)\partial_xG+\gamma xG .
\]
Ohkubo~\cite{Ohkubo} studied Lie closure when $\gamma$ is proportional
to $\lambda$. Suppose the real span of the triples $(\lambda(t),\mu(t),\gamma(t))$
has a given basis $(\lambda_i,\mu_i,\gamma_i)$ with rational entries. Put $\delta_i=\lambda_i-\mu_i$ and
$E=y\partial_y$. The map $a\partial_x+b\mapsto a\partial_x+bE$
preserves brackets and is injective, as one sees by acting on $yG(x)$.
Thus the operators are represented by the planar fields
$X_i=(\lambda_i x^2+\delta_i x)\partial_x+\gamma_i xE$. We find
\[
 [X_i,X_j]-\delta_i X_j+\delta_j X_i
       =(\lambda_i\gamma_j-\lambda_j\gamma_i)x^2E .
\]
If all $\lambda_i\gamma_j-\lambda_j\gamma_i$ vanish, the span is closed. Otherwise choose a nonzero
minor with $\lambda_i\ne0$. It supplies $Z=x^2E$. The fields $h(x)E$
commute and satisfy $[X_i,h(x)E]=(\lambda_i x^2+\delta_i x)h'(x)E$.
On $y=1$ the orbit starts at $x^2$ and each step raises the degree by
one, proving \textup{(C3)}. The iterates retain the factor $x^2$ and
have successive degrees $2,3,\ldots$, so they span $x^2\Q[x]E$.
Thus $\A=\Span\{X_i\}\oplus x^2\Q[x]E$ in this case.

Hence closure is finite precisely when births are absent or
$\gamma(t)=\beta\lambda(t)$ for a constant $\beta$. The death rate
is unrestricted. For instance, switching between $(1,0,1)$ and
$(1,1,1+\varepsilon)$ gives dimension two at $\varepsilon=0$ and
infinite dimension for every positive rational $\varepsilon$.
\end{example}

\begin{example}\label{ex:control}
\emph{(Superposition and exact interpolation)} We consider the problem of steering $N$ distinct points in the plane
to $N$ prescribed distinct points in a given order by means of the same
controls. This is the problem of exact interpolation for controlled
neural ordinary differential equations~\cite{CLT,GV}. Let
\[
 \dot z_j=u(t)+v(t)\bigl(i+P(z_j)\bigr),\qquad
 j=1,\ldots,N,\qquad P\in\Q[z],\quad d=\deg P\ge2 .
\]
Here $u$ and $v$ are piecewise constant functions taking arbitrary real
values. We require existence up to the final time only for the prescribed
initial data.
For $d=2$ arbitrary configurations can be matched \emph{exactly when
$N\le3$}. For $d\ge3$ they can be matched \emph{for every finite $N$}.

In particular, consider the following transfer of four points
\[
 (0,1,2,3)\longmapsto(0,1,2,4).
\]
This is impossible for $P=z^2$ and possible for $P=z^2+\varepsilon z^3$
with any nonzero~$\varepsilon\in\Q$.

Identify a complex polynomial $f(z)$ with the real polynomial field
$(\operatorname{Re} f,\operatorname{Im} f)$ in $z=x+iy$. Then
$[f,g]=fg'-gf'$. Repeated bracketing of $i+P$ with $1$ gives
$P',\ldots,P^{(d)}$, which span $1,z,\ldots,z^{d-1}$.
Subtracting lower terms leaves $W=i+cz^d$ with $c\ne0$.
Since $[z,W]=-i+(d-1)cz^d$, we obtain both $i$ and $z^d$.

For $d=2$ the six fields $1,z,z^2,i,iz,iz^2$ form a basis.
Indeed, $[i,z^2]=2iz$ and $[iz,z^2]=iz^2$, and the bracket of two
quadratics has degree at most two. The common Riccati flow acts by
M\"obius transformations~\cite{CM}. A transformation fixing $0,1,2$
is the identity, which rules out the displayed transfer and hence
universal interpolation for $N\ge4$.

For $d\ge3$ the pair $g=z^2,h=z^3$ gives
\textup{(C1)} at the origin along $y=0$. Indeed, in the coordinate
order $(y,x)$ the field $z^k$ has $u_k=(0,k-1)$ and $U_k=(k,1)$
in~\eqref{eq:symbol}. Thus $\mathbf b(g,h)=(4,1)$ and
$\kappa(g,h)+j\lambda(g)=2+j$.

It remains to establish the interpolation property. For this purpose
we use the identities
\[
 [z^2,z^k]=(k-2)z^{k+1}\quad(k\ge3),\qquad
 [i,z^{k+1}]=(k+1)iz^k\quad(k\ge0),
\]
which show that for $d\ge3$ the real Lie algebra contains every
complex polynomial vector field of the above form.

Brackets act componentwise on ordered configurations. By Lagrange
interpolation, polynomials of degree at most $N-1$ prescribe arbitrary
velocities at the $N$ points. Thus the lifted Lie algebra has rank $2N$
for $N\le3$ in the quadratic case and for all $N$ in the higher-degree
case. By the orbit theorem of Sussmann~\cite{Sussmann} every orbit is then open.
The space of ordered configurations of distinct points in the plane is
connected, so there is just one orbit. Controls of either sign realize
each finite concatenation of local flows.
\end{example}

\begin{example}\label{app:vertices}
\emph{(Newton polytopes)} We compare the local test with the conditions of
Treumova et~al.~\cite[Theorem~5.2]{TLM}. Write a Laurent monomial vector field in the
form $M(u,U)=x^u\sum_i U_ix_i\partial_i$ and denote by $N_X$ the
convex hull of the exponents occurring in $X$. Condition~(ii) requires
that the sum of the chosen vertices be a vertex of the Minkowski sum
$N_X+N_Y$. Condition~(iii) requires that the corresponding monomial
fields have a nonzero bracket.

To examine the role of the latter condition, let
$W=x\partial_x-y\partial_y$, $X=xW$ and $Y=yW$. The two Newton
polytopes are singletons, and their sum consists of a vertex of
Euclidean norm $\sqrt2$. The two cross-pairings are $-1$ and $1$,
and conditions~(iv) and~(v) do not apply. Direct computation gives
\[
 \begin{aligned}
   Z=[X,Y]&=-2xyW, & [X,Z]&=2x^2yW,\\
   {[Y,[Y,X]]}&=2xy^2W, & \ad_X^3Y&=\ad_Y^3X=0.
 \end{aligned}
\]
Thus both sequences of iterated brackets obtained by fixing one
of the two generators terminate, although the first bracket is
nonzero. The algebra itself is infinite-dimensional, since
$\ad_Z^jX=(-2xy)^jX$ for every $j\ge0$.

A sufficient condition for the sequence $(\ad_X^jY)_{j\ge0}$ to be
linearly independent can be obtained as follows. Choose monomials
$M(u,U)$ of $X$ and $M(v,W)$ of $Y$ such that $u\ne0$ and $u+v$ is a
vertex of $N_X+N_Y$. Require~\eqref{eq:witness} with
$(u_g,U_g)=(u,U)$ and $(u_h,U_h)=(v,W)$. A linear functional uniquely
maximized at $u+v$ on the Minkowski sum attains its maximum on each
summand uniquely at $u$ and $v$, respectively. Hence only the chosen
monomials can contribute to the exponent $v+ju$ in $\ad_X^jY$. By
the recurrence in the proof of Lemma~\ref{lem:chain}, this contribution
is nonzero for every $j$. The supports of the iterates are therefore
unbounded. Since a finite-dimensional space of polynomial fields has
bounded support, the iterates span an infinite-dimensional space.
Any linear dependence would make this span finite-dimensional by
successive application of $\ad_X$.
\end{example}

\begin{example}\label{ex:necessity}
\emph{(A failure of the vertex criterion)} We now give an infinite-dimensional algebra in which no pair of
elements satisfies both conditions~(ii) and~(iii) of the preceding example. Set $s=x-y$ and consider
\begin{equation}\label{eq:vertex-example}
 \xi_1=((1+y^2)s^2+y^2s)\partial_x,\qquad \xi_2=ys^2\partial_x .
\end{equation}
The fields $y^{2j+1}s^2\partial_x$, $j\ge0$, commute with one another,
and $\ad_{\xi_1}$ maps each of them to the next one. Since $\xi_2$ is
the first of these fields, the algebra is infinite-dimensional.
Moreover, every nonzero element has the form $f\partial_x$, where
\[
 f=s^2q(y)+ay^2s=qx^2+(-2yq+ay^2)x+y^2(q-ay),\quad
 q=a(1+y^2)+\beta(y),
\]
with $a\in\Q$ and $\beta$ an odd polynomial. Put $l=\ord_0 q$ and
$h=\deg q$. The lowest and highest powers of $y$ in $q$ and $q-ay$
coincide. Indeed, for $a=0$ the polynomials are identical, whereas for
$a\ne0$ we have $l=0$ and $h\ge2$. The coefficient of $x$ in $f$
contains only powers between $l+1$ and $h+1$. Consequently, the Newton
polytope of $f\partial_x$ is the convex hull of
\[
 (1,l),\quad(1,h),\quad(-1,l+2),\quad(-1,h+2).
\]
The values of a linear functional $(r,t)$ at $(1,j)$ and $(-1,j+2)$
differ by $2(r-t)$, independently of $j$. Hence a functional exposing a
unique vertex of each of two such polytopes selects the same first
coordinate in both. Whenever condition~(ii) holds, the two monomial
directions are multiples of $(1,0)$ and their exponents have equal first
coordinates. By~\eqref{eq:monomial} their bracket vanishes, in
contradiction to condition~(iii). Thus the required vertex pair
in Treumova~et~al.~\cite{TLM} does not exist even if the search is extended to all
elements of the algebra. A procedure alternating this test with the
computation of successive Lie brackets cannot terminate on
input~\eqref{eq:vertex-example}.
\end{example}

\begin{example}\label{ex:three}
\emph{(Vector fields in three variables)} To see where the dimension of the ambient space enters the construction
of an invariant direction, consider the four fields
\[
 A=\partial_z+z(x\partial_x+y\partial_y),\qquad
 E=x\partial_y,\qquad F=y\partial_x,\qquad U=\partial_x .
\]
They generate the Lie algebra
\[
 (\Q A\oplus\Span\{E,F,[E,F]\})\ltimes
 (\Q[z]\partial_x\oplus\Q[z]\partial_y).
\]
Indeed, $[E,U]=-\partial_y$, and $\ad_A$ acts on both translation
coefficients by $d/dz-z$. Starting with the constant polynomial $1$,
we thus obtain a polynomial of every degree in each component. The
three linear fields $E,F,[E,F]$ span a Lie algebra, commute with $A$
and preserve the abelian space of translations.

If a field has order at least two at a given point, its $z$-component
forces the coefficient of $A$ to vanish. Its first derivatives with
respect to $x$ and $y$ then force the coefficients of all three linear
fields to vanish. It follows that all initial Taylor parts of order at
least two commute at every point.

Nevertheless, the algebra normalizes no rational direction. Indeed,
suppose that $V$ represents such a direction. Since both $\partial_i$
and $z\partial_i$ belong to the algebra for $i=x,y$, the field
\[
 [z\partial_i,V]-z[\partial_i,V]=-V(z)\partial_i
\]
must be parallel to $V$ for both choices of $i$. Hence $V(z)=0$.
Normalization by $\partial_x$ and $\partial_y$ implies that the ratio
of the horizontal components, with a nonzero component in the
denominator, is independent of $x$ and $y$. After rescaling we may
therefore write $V=a(z)\partial_x+b(z)\partial_y$. The relations
$[E,V]=-a\partial_y$ and $[F,V]=-b\partial_x$ show that both brackets
can be parallel to $V$ only if $a=b=0$. In this example the invariant
horizontal distribution has rank two.
\end{example}

\section{Conclusions}\label{sec:conclusion}

We have considered the problem of deciding whether a finite set of
polynomial vector fields with rational coefficients generates a
finite-dimensional Lie algebra. In one variable the construction of
the commutators of length at most three gives a necessary and sufficient
test. In two variables we have proved that an algebra is infinite-dimensional
if and only if it admits one of four types of certificates.
The verification of these conditions involves linear algebra,
polynomial arithmetic and the determination of integral roots of
univariate polynomials.

The two algorithms differ in the way in which the termination of the
computation is achieved. For homogeneous generators, a noncommuting
pair of fields of degree greater than one either proves infinite
dimension or determines a bound for the computation of the homogeneous
components. For arbitrary generators we compute successive commutators
and simultaneously search for a certificate. Although each proposed
certificate can be verified in finitely many steps, our proof gives
no useful estimate for the number of candidates to be examined.
The direct construction of such certificates from the generators
is therefore of interest for an efficient implementation.

An extension to more than two variables requires further investigation.
In the local analysis we have used the factorization of binary forms
into linear factors. In the analysis at the generic point we have used
the fact that an infinite-dimensional abelian family of higher order
terms on the plane has rank one. As illustrated by
Example~\ref{ex:three}, already in three variables the corresponding
invariant distribution may have rank two and need not contain an
invariant rational direction.

\pdfbookmark[1]{References}{references}

\end{document}